\documentclass[11pt]{amsart}

\usepackage{amsmath}
\usepackage{amssymb}
\usepackage{graphicx}
\usepackage{todonotes}
\usepackage{bm}
\usepackage{color, soul, cancel}
\usepackage{ulem}

\newtheorem{theorem}{Theorem}[section]

\newtheorem{lemma}[theorem]{Lemma}
\newtheorem{proposition}[theorem]{Proposition}
\theoremstyle{definition}
\newtheorem{definition}[theorem]{Definition}

\newtheorem{remark}[theorem]{Remark}

\newtheorem{assump}{Assumption}[section]

\numberwithin{equation}{section}

\newcommand{\Ra}{{\rm{Ra}}}
\newcommand{\Nu}{{\rm{Nu}}}
\newcommand{\ub}{{\bm{u}}}
\newcommand{\xx}{{\bm{x}}}
\newcommand{\yy}{{\bm{y}}}
\newcommand{\zz}{{\bm{z}}}
\newcommand{\kk}{{\bm{k}}}
\newcommand{\vv}{{\bm{v}}}
\newcommand{\xib}{{\bm{\xi}}}
\newcommand{\etab}{{\bm{\eta}}}
\newcommand{\D}{{\mathcal{D}}}
\newcommand{\R}{{\mathbb{R}}}

\renewcommand{\zz}{\bm{z}}

\title[Scaling Bounds for Stochastic Porous Media Convection]{Scaling Bounds for Stochastic Porous Media Convection}

\author{Franco Flandoli}
\address{Scuola Normale Superiore di Pisa, Piazza dei Cavalieri 7, 56126 Pisa, Italy}
\email{\tt franco.flandoli@sns.it}
\author{Theresa Lange}
\address{Max-Planck Institute for Mathematics in the Sciences, Inselstr. 22-26, 04103 Leipzig, Germany}
\email{\tt theresa.lange@mis.mpg.de}
\author{Camilla Nobili}
\address{School of Mathematics and Physics, University of Surrey, Guildford, Surrey GU2 7HX, UK}
\email{\tt c.nobili@surrey.ac.uk}



\begin{document}

\begin{abstract}
We study a stochastic model of convection in a horizontally periodic fluid-saturated porous  layer and derive upper bounds for the Nusselt number $\Nu$ in terms of the Rayleigh number $\Ra$ in the infinite Prandtl--Darcy regime. The stochastic forcing is introduced through a parametrization of temperature fluctuations, inspired by models in meteorology and oceanography.

Our main objective is to test a recently developed strategy for scaling bounds in stochastic convection, introduced in \cite{FLN26a} and \cite{FLN26b}, within this simplified setting. Despite the relative tractability of the model, the analysis requires a careful study of the Green function in the positive half-space and of the induced velocity covariance structure. Under rather intuitive assumptions on the covariance structure of the stochastic temperature fluctuations, it turns out that we are able to reproduce the classical heat-transport scaling $\Nu\lesssim \Ra$. The resulting fluctuations are characterized by a prescribed horizontal correlation profile and a boundary-layer modulation of their intensity.

 This provides yet another implementation of the approach of \cite{FLN26a} in a stochastic framework.
\end{abstract}

\maketitle

\section{Introduction}
\noindent
In this paper we study a model of convection in a fluid-saturated porous layer. In particular, we focus on deriving quantitative estimates for the Nusselt number $\Nu$ as a function of the Rayleigh number $\Ra$ for the infinite Prandtl--Darcy problem in three spatial dimensions. An upper bound for this model was derived by Doering and Constantin \cite{DC98}, who, through a rigorous implementation of Malkus' marginal stability argument, showed that
\[\Nu \lesssim \Ra\quad\text{ as }\Ra \to \infty.\]
On the one hand, in \cite{otero2002bounds}, the author investigates the complex nonlinear dynamics arising from the interplay between buoyancy and incompressibility in 3D porous media convection, exploiting the relatively simple coupling between the heat advection--diffusion equation and Darcy's law. Their study combines numerical experiments with analytical considerations to better understand both the physical mechanisms driving the flow and the mathematical structures underlying the model.
Interestingly, their numerical results suggest that, at sufficiently large Rayleigh numbers, the heat transport deviates from the classical scaling and is better described by a law of the form
$$\Nu \sim \Ra^{0.9}.$$
This behavior appears robust over nearly a decade in $\Ra$, and is associated with a transition to a more complex dynamical regime in which long-range spatial coherence is lost. However, it remains unclear whether this scaling reflects a genuine asymptotic regime, or whether it is a transient effect preceding a crossover back to the linear scaling $\Nu \sim \Ra$ predicted by the upper bound.
On the other hand, more recently a series of works by Hewitt, Neufeld, and Lister \cite{hewitt2012ultimate,hewitt2014high} develop a coherent picture of high-Rayleigh number convection in porous media, combining numerical, theoretical, and reduced modeling approaches. High-resolution simulations in three-dimensional (statistically steady) porous media show that, for $\Ra\lesssim 2\times 10^4$, the Nusselt number follows the linear scaling $\Nu\sim \Ra$, with $\Nu$ approximately $40\%$ larger than in two dimensions, and the flow organizes into increasingly well-defined columnar structures that are well captured by a heat-exchange type model with horizontal wavenumber selection and a linear background temperature profile. 
For further studies on vigorous porous media convection, we refer to the interesting review paper \cite{hewitt2020}. We also mention \cite{wen2013computational}, where the authors investigate the important question of how the Nusselt number depends on the domain aspect ratio at high $\Ra$.

Given the inherent computational limitations of numerical approaches, a theoretical analysis is essential to determine which of the proposed scaling scenarios is actually realized. This provides a primary motivation for the present work. More broadly, our paper develops an application of a recently introduced approach to scaling bounds, presented in \cite{FLN26a} and explored in the context of Rayleigh–Bénard convection in \cite{FLN26b}. 
In this work we adopt minimal modeling assumptions for the temperature fluctuations driving Darcy's law, namely Gaussianity, delta-correlation in time, and finite spatial variance. While these assumptions clearly constitute a strong idealization of the underlying physical processes, they provide a tractable framework in which meaningful analytical progress can be made. In particular, results obtained under such simplified conditions, if sufficiently robust, may serve as a foundation for the study of more realistic models.

Within this framework, the large-scale deterministic temperature field, evolving diffusively, is advected by a stochastic velocity field. These modeling choices are inspired by commonly used stochastic parameterizations of convection in meteorology and oceanography.
More precisely, the velocity field evolves according to Darcy's law with stochastic forcing,
$$\ub + \nabla p = \Ra S \boldsymbol{e}_{x_3},$$
where the stochastic fluctuations appearing on the right-hand side are modeled as
$$S = \sqrt{\mathcal{Q}_S}\,\dot{W},$$
with $\dot{W}$ denoting space--time white noise and the covariance operator $\mathcal{Q}_S$ prescribing the spatial correlation structure. This modeling ansatz accounts for the intuition of high temperature fluctuations dominating the influence on the velocity field. Yet we stress that this is a stochastic parametrisation, which should be regarded as a first approximation of the full model rather than the full model itself. In the full Darcy-Boussinesq system, the buoyancy term on the right-hand side is $\Ra\,T\boldsymbol e_{x_3}$, thus a natural refinement would be to split the temperature into a large-scale part as well as small-scale fluctuations, and to consider a forcing of the form $\Ra\,(T+S)\boldsymbol e_{x_3}$. The analysis related to such an ansatz then requires a combination of deterministic and stochastic approaches. The core focus of this manuscript, however, is to establish the solely stochastic case which is to our belief original. We refer the reader to \cite{FLN26b} for a more extensive discussion of the modelling assumptions behind this parametrisation.

By linearity of Darcy's law, the velocity field is slaved to the temperature fluctuations, and thus inherits a stochastic form of type
$$\ub = \sqrt{\mathcal{Q}_\ub}\,\dot{W},$$
where $\mathcal{Q}_\ub$ is determined from $\mathcal{Q}_S$ through the elliptic structure of the system. Accordingly, the large-scale temperature field satisfies the stochastic advection--diffusion equation
$$\mathrm{d}T + \bigl( (\sqrt{\mathcal{Q}_\ub} \circ \mathrm{d}W_t)\cdot \nabla \bigr) T
= \Delta T\,\mathrm{d}t,$$
where the stochastic transport is understood in the Stratonovich sense. The modeling assumptions on the temperature fluctuations, encoded in the covariance operator $\mathcal{Q}_S$ (or equivalently in its kernel $q_S$), determine the structure and regularity of the stochastic advection field, and therefore play a central role in the resulting parabolic dynamics for $T$. Under natural structural assumptions on the covariance kernel $q_S$ in the horizontally periodic layer $\mathbb{T}^2_L\times(0,1)$ - including horizontal stationarity, symmetry, and vanishing fluctuations at the boundary - we prove that, if
$$|\Delta_{\xx'}\Delta_{\yy'}q_S(\xx,\yy)|
\le m(x_3)m(y_3)h(\xx'-\yy'),$$
for some bounded periodic $h$ and
$$m(r)\lesssim (r(1-r))^\beta,
\qquad
\beta>0,
$$
then
$$\Nu \lesssim \Ra.$$
Here we denote $\xx = (\xx',x_3)$, and $h$ controls the horizontal correlation structure of the fluctuations, while $m$ describes their intensity.
As discussed in \cite{FLN26a,FLN26b}, this result bears some resemblance to the wall-to-wall optimal transport framework introduced in \cite{hassanzadeh2014wall}. The underlying optimization principle, however, is fundamentally different. In the wall-to-wall setting, one seeks velocity fields that maximize transport, whereas here one designs the covariance structure $q_S$ of the stochastic temperature fluctuations. The resulting transport bound is therefore determined by the prescribed spatial correlations and fluctuation intensity rather than by a prescribed flow field.

More specifically, we achieve the estimate $\Nu\lesssim\Ra$ by fluctuations whose horizontal correlation profile is independent of the distance from the wall, with only the amplitude varying across the layer through the boundary-layer factor $m$. In the positive half-space $\mathbb R^2\times(0,\infty)$, where the core estimates are derived (c.f. Proposition \ref{prop:halfspace}), the natural condition is $h\in L^1(\mathbb R^2)$, which may be viewed as a quantitative decorrelation assumption in the horizontal directions, and is naturally compatible with horizontal stationarity. Since $q_S(\xx,\yy)$ depends only on the horizontal displacement $\xx'-\yy'$, the decay assumptions are naturally expressed in terms of this variable. In the periodic setting of Theorem \ref{theorem:main}, the $L^1(\mathbb R^2)$-integrability imposed on the horizontally differentiated covariance has to be replaced by a condition on the periodic profile $h$, namely its boundedness.

The assumptions discussed above concern the covariance structure of the temperature fluctuations and suffice to control $q_{3,3}(\xx,\xx)$, the only component of the velocity covariance matrix $[q_{i,j}(\xx,\xx)]_{i,j=1,2,3}$ entering the definition of the Nusselt number. To obtain regularity estimates for the remaining covariance coefficients $q_{i,3}(\xx,\xx)$, however, additional assumptions on $q_S$ are needed. 

\section{Notation}
Throughout the manuscript we use the following notation:
\begin{itemize}
    \item the space vector $\xx=(\xx',x_3)$;
    \item the velocity vector $\ub=(\ub',u_3)$;
    \item horizontal spatial derivatives:
    \[\nabla'_{\xx} = \nabla_{\xx'} = (\partial_{x_1},\partial_{x_2})^T, \quad \Delta'_{\xx}=\Delta_{\xx'} = \partial_{x_1}^2 + \partial_{x_2}^2;\]
    \item horizontal space average in $\xx'$ 
\[\langle (\cdot) \rangle' := \frac{1}{L^{2}}\int_{[0,L)^2} (\cdot)\, {\rm d} \xx';\]
and $\mathbb{T}_L^2 := (\mathbb{R}\setminus L \mathbb{Z})^2$
    \item long-time average
\[\overline{(\cdot)} := \limsup_{t_0 \rightarrow \infty} \frac{1}{t_0} \int_0^{t_0} (\cdot)\,{\rm d}s;\]
	\item average in a probability space $(\Omega, \mathcal{F}, \mathbb{P})$
	\[\mathbb{E}[(\cdot)] := \int_{\Omega} (\cdot)\, {\rm d} \mathbb{P}.\]
\end{itemize}

\section{Main result}
\noindent
On the three-dimensional horizontally periodic layer\\ $\D =\left\{ \xx = (\xx', x_3): \xx' \in \mathbb{T}_L^2, x_3 \in[0,1]\right\}$ we will consider the following evolution equations
\begin{align}
	\partial_t T + (\ub \cdot \nabla) T&= \Delta T,\label{eq:HalfSpaceAdvDiff-T}\\
	\ub + \nabla p &= \Ra S \bm{e}_{x_3},\label{eq:HalfSpaceAdvDiff-u}\\
	{\rm div}(\ub) &= 0 \label{eq:HalfSpaceAdvDiff-divu}
\end{align}
with boundary conditions
\begin{align}
	T(t, \xx', 0) &= 1, \quad T(t, \xx', 1) = 0\label{eq:HalfSpaceTBddCond}\\
	u_3(\xx', 0) &= 0. \quad u_3(\xx', 1) = 0. \label{eq:HalfSpaceWBddCond}
\end{align}
The term $S$ shall be of the form
\begin{equation}\label{eq:defS}
    S = \sqrt{\mathcal{Q}_S}\dot{W}
\end{equation}
where $\dot{W}$ represents space-time white noise on a given probability space $(\Omega, \mathcal{F}, \mathbb{P})$ and the covariance operator $\mathcal{Q}_S$ encodes spatial correlations and in particular the (formal) boundary conditions $S(t, (\xx', 0)) = S(t, (\xx', 1)) = 0$ (as enforced by the deterministic boundary conditions \eqref{eq:HalfSpaceTBddCond}). Therefore $S$ shall be the formal time derivative of a cylindrical Brownian motion (with respect to a divergence-free complete orthonormal system). Formally the following computations hold: first observe that
\[\Delta p = \Ra \partial_3 S\]
using that $\ub$ is divergence-free. Hence applying $\Delta$ to \eqref{eq:HalfSpaceAdvDiff-u} and inserting the above we obtain
\[\Delta \ub + \Ra \nabla \partial_3 S = \Ra \Delta S \bm{e}_3\]
which yields
\begin{equation}\label{eq:FormalU}
\ub = \Ra \Delta^{-1}\begin{pmatrix}
    -\nabla' \partial_3 \\ \Delta'
\end{pmatrix}S.
\end{equation}
Hence also $\ub$ is of the form
\begin{equation}\label{eq:uNoise}
    \ub = \sqrt{\mathcal{Q}_\ub}\dot{W}.
\end{equation}
In the following we choose \eqref{eq:uNoise} to be understood in Stratonovich sense. Thus inserting \eqref{eq:uNoise} into \eqref{eq:HalfSpaceAdvDiff-T}, we obtain the following stochastic evolution equation for the temperature
\begin{equation}\label{eq:StratForm}
	{\rm d} T + \left(\left(\sqrt{\mathcal{Q}_\ub} \circ {\rm d} W_t\right)\cdot \nabla \right)T = \Delta T {\rm d}t
\end{equation}
in the sense of Stratonovich integration (denoted by $\circ$).\\
\noindent
For $i,j = 1,\dots, 3$ denote $Q_\ub$ the kernel of $\mathcal{Q}_\ub$ as well as
\begin{align*}
    q_{i,j}(\xx,\yy) &:= (Q_\ub(\xx,\yy))_{i,j},\\
    \widetilde{q}_{i,j}(\xx) &:= q_{i,j}(\xx,\xx),\\
    \widetilde{Q}_\ub(\xx) &:= [\widetilde{q}_{i,j}(\xx)]_{i,j=1,\dots,3},
\end{align*}
then formally we can convert \eqref{eq:StratForm} into the following It{\^o} representation:
\begin{equation}\label{eq:ItoForm}
	{\rm d} T + \left(\left(\sqrt{\mathcal{Q}_\ub} {\rm d} W_t\right)\cdot \nabla \right)T = {\rm div}\left(\left({\rm Id} + \frac{1}{2} \widetilde{Q}_\ub\right) \nabla T\right){\rm d}t.
\end{equation}
For a more detailed exposition, refer e.g. to \cite{CG24}.\\
\noindent
Assume 
\begin{equation}\label{eq:regTildeQ}
    \widetilde{Q}_\ub \in W^{1,\infty}(\D).
\end{equation}
We set
\[
H:=H^1_0(\mathcal D),\qquad V:=H^2(\mathcal D)\cap H^1_0(\mathcal D),
\]
where $H^1_0(\mathcal D)$ denotes functions periodic in $\xx'$ with zero trace at
$x_3\in\{0,1\}$, and
\[
\mathcal A f:=\sum_{i,j=1}^3\partial_i\Big(\big(\delta_{i,j}+\tfrac12\widetilde q_{i,j}\big)\partial_j f\Big),
\qquad D(\mathcal A):=V .
\]
By \eqref{eq:regTildeQ}, $\mathcal A$ is uniformly elliptic, self-adjoint and non-positive,
and generates an analytic semigroup $e^{t\mathcal A}$, $t\ge0$, on $H$ (see \cite{FLN26a}). Further let $\widetilde{\mathcal A}$ be the natural extension of $\mathcal A$ to $H^2(\D)$ with values in $L^2(\D)$.

\begin{definition}\label{def:solution}
Let $\tau>0$ and let $\mathfrak T=\mathfrak T(x_3)$ be a smooth deterministic
function with $\mathfrak T(0)=1$, $\mathfrak T(1)=0$. Given $T_0$ with
$\mathcal T_0:=T_0-\mathfrak T\in H$, we say that $T$ is a
\emph{probabilistically strong, mild solution} of \eqref{eq:ItoForm} if
$\mathcal T:=T-\mathfrak T\colon\Omega\times[0,\tau]\to H$ satisfies
\begin{equation}\label{eq:MildForm}
\begin{aligned}
\mathcal T(t)=&\, e^{t\mathcal A}\mathcal T_0
+\int_0^t e^{(t-s)\mathcal A}\widetilde{\mathcal A}\mathfrak T\,{\rm d}s\\
&-\int_0^t e^{(t-s)\mathcal A}\big(\sqrt{\mathcal Q_\ub}\,{\rm d}W_s\big)\cdot\nabla\mathcal T(s)
-\int_0^t e^{(t-s)\mathcal A}\big(\sqrt{\mathcal Q_\ub}\,{\rm d}W_s\big)\cdot\mathfrak T'\,\bm{e}_{x_3}.
\end{aligned}
\end{equation}
\end{definition}
In particular, it follows from \eqref{eq:MildForm} that $\mathcal{T}$ lies in $C([0,\tau];H)\cap L^2(0,\tau;V)$ and is progressively measurable, and furthermore it holds
\begin{equation}\label{eq:energy}
\mathbb E\left[\sup_{s\le t}\|\nabla\mathcal T(s)\|^2_{L^2(\mathcal D)}\right]
+\mathbb E\left[\int_0^t\|\mathcal T(s)\|^2_{H^2(\mathcal D)}\,{\rm d}s\right]<\infty .
\end{equation}
The estimate \eqref{eq:energy} gives the natural finite-time energy bound for the
stochastic solution $T$. Passing to expectations is compatible with this
estimate and yields the corresponding strong formulation for
$E=\mathbb E[T]$:
\begin{align}
    &\partial_t E = {\rm div}\left(\left({\rm Id} + \frac{1}{2} \widetilde{Q}_\ub\right)\nabla E\right),\label{eq:E-strip}\\
    &E(t,\xx',0) = 1, \quad E(t,\xx',1) = 0, \quad \text{periodic in }\xx'. \label{eq:E-bc}
\end{align}
For the precise details on existence of solutions to \eqref{eq:MildForm} as well as \eqref{eq:E-strip}-\eqref{eq:E-bc} we refer the reader to \cite{FLN26a}. In particular, by \eqref{eq:energy} and Jensen's inequality, $E$ satisfies $E-\mathfrak T\in L^2(0,\tau;V)$. Hence, by the trace theorem,
$\partial_3E(t,\cdot,0)\in H^{1/2}(\D)$ for a.e.\ $t$, (where $\partial_3$ denotes the partial derivative in the vertical direction $x_3$) and the
Nusselt number in Definition \ref{def:Nu} is well defined.\\

Denoting $q_S$ the kernel of $\mathcal{Q}_S$, i.e.
\begin{equation}\label{eq:defQS}
    \mathcal{Q}_S\phi(\xx) = \int_\D q_S(\xx,\yy)\phi(\yy){\rm d}\yy,
\end{equation}
then for $\mathcal{Q}_S$ to be a covariance operator, $q_S$ is hence symmetric, positive semidefinite, meaning
$$\int_{\D}\int_{\D}q_S(\xx,\yy)\phi(\xx)\,\phi(\yy)\, {\rm d}\xx\,{\rm d}\yy\geq 0\quad \forall \phi\in L^2(\D) $$
and satisfies $q_S \in L^2(\D \times \D)$ as well as $\widetilde{q}_S(\cdot) := q_S(\cdot,\cdot) \in L^1(\D)$. Furthermore we impose the following structural properties:
\begin{assump}\label{assump:q_S}[Structural assumptions on $q_S$]
Assume that the kernel $q_S$ in \eqref{eq:defQS} satisfies the following properties:
\begin{itemize}
	\item \textit{boundary conditions}: $q_S$ is zero at the boundary, i.e. satisfies
    		\begin{equation}\label{qS-bdd}
        		q_S(x,y)=0 \quad\text{if } x_3\in\{0,1\} \text{ or } y_3\in\{0,1\}.
    		\end{equation}
    \item \textit{horizontal stationarity}: $q_S$ satisfies
\begin{equation}\label{hor-stat}
q_S(\boldsymbol x+(\boldsymbol v',0),\boldsymbol y+(\boldsymbol v',0))=q_S(\boldsymbol x,\boldsymbol y)
\qquad\text{for all }\boldsymbol x,\boldsymbol y\in\mathcal D,\ \boldsymbol v'\in\mathbb T^2_L .
\end{equation}

\end{itemize}
\end{assump}
\noindent
We define the Nusselt number within this framework in the following way: 
\begin{definition}\label{def:Nu}
	The averaged upward heat flux% of the system \eqref{eq:StratForm}
    , also called the Nusselt number, is defined by
	\begin{equation}\label{eq:Nu}
		\Nu := - \left.\overline{\langle \partial_3 \mathbb{E}\left[T\right]\rangle'}\right|_{x_3 = 0}.
	\end{equation}
\end{definition}
For a rigorous justification we refer to \cite{FLN26a}. Our main result is the following:
\begin{theorem}\label{theorem:main}
Let $L>0$, $\D=\mathbb T^2_L\times(0,1)$, and let $(T,\ub)$ solve
\eqref{eq:HalfSpaceAdvDiff-T}--\eqref{eq:HalfSpaceAdvDiff-divu} with boundary conditions \eqref{eq:HalfSpaceTBddCond}--\eqref{eq:HalfSpaceWBddCond}, periodic in $\xx'$, in the
sense of Definition \ref{def:solution}. Let the covariance kernel $q_S$ satisfy
Assumption \ref{assump:q_S}, and suppose furthermore that, for $i,j=1,2$ and all
$\xx,\yy\in \D$,
\begin{equation}\label{eq:cov-assumption}
\begin{aligned}
&|\Delta'_{\xx}\Delta'_{\yy}q_S(\xx,\yy)|
+|\Delta'_{\xx}\partial_{y_i}\partial_{y_3}q_S(\xx,\yy)|
+|\partial_{x_j}\partial_{x_3}\partial_{y_i}\partial_{y_3}q_S(\xx,\yy)|\\
&\qquad\le m(x_3)\,m(y_3)\,h(\xx'-\yy'),
\end{aligned}
\end{equation}
where $h\colon\mathbb R^2\to[0,\infty)$ is $L$-periodic in each horizontal
direction and bounded, and $m\colon(0,1)\to[0,\infty)$ satisfies
\[
m(r)\le\big(r(1-r)\big)^\beta\qquad\text{for some }\beta>0.
\]
Then the Nusselt number defined in (3.21) satisfies
\[
\mathrm{Nu}\le C\,\mathrm{Ra}\qquad\text{for all }\mathrm{Ra}\ge2,
\]
where $C$ depends only on $\|h\|_{L^\infty}$; in particular, $C$ is
independent of $L$, $\mathrm{Ra}$ and $\beta$.
\end{theorem}
Remarkably, the final scaling of the Nusselt number does not depend on the choice of $\beta$.

Observe also that the above condition reflects the anisotropic structure of the problem. The factor $m$ encodes the vertical boundary-layer scaling of the fluctuations, while $h$ controls their horizontal correlation profile. As a consequence, the horizontal correlations remain localized on the same spatial scale throughout the layer, whereas the fluctuation intensity varies with the distance from the boundary through the factor $m(x_3)m(y_3)$.

\medskip
The proof of Theorem \ref{theorem:main} relies on quantitative estimates for the coefficient
\[\widetilde q_{3,3}(\xx)=\mathrm{Ra}^2\int_{\D}\int_{\D}
K_{3,3}(\xx,\yy)\,q_S(\yy,\zz)\,K_{3,3}(\xx,\zz)\,{\rm d}\zz\,{\rm d}\yy,\]
the variance of the vertical velocity component, which is the only entry
of $\widetilde Q_\ub$ that enters the bound on the Nusselt number (see Step 1 in Section \ref{section:proof}). In order to keep the argument as transparent as possible, we state the crucial estimate in a setting where the kernels are explicitly accessible, namely the positive half-space $\D^{\rm hs}=\mathbb R^2\times(0,\infty)$. Transferring these estimates from the positive half-space to the horizontally periodic box $\mathcal D$ requires three further ingredients: an extension of the covariance to the periodic half-space, an unfolding argument for the periodic kernels, and estimates for a corrector which account for the upper plate. These ingredients are not displayed in detail in this paper; instead, we refer to \cite{FLN26b} where they are carried out precisely in the context of Rayleigh-B\'enard convection. In contrast, the positive half-space estimates are reproduced here in full, since they show how the bound on $\widetilde q_{3,3}$ arises.

In $\D^{\rm hs}$, consider the kernel $K_{3,3} :=\Delta'_{\yy}G$ where $G$ denotes the
Dirichlet Green's function 
\begin{equation*}\label{green-kernel}
	G(\xib,\etab) =-\frac1{4\pi}\left( \frac{1}{|\xib - \etab|}-\frac{1}{|\xib^* - \etab|}\right)\,.
\end{equation*}
\begin{proposition}\label{prop:halfspace}
Let $\D^{\rm hs}:=\R^2\times(0,\infty)$ and let $q_S^{\rm hs}$, defined on $\D^{\rm hs}\times\D^{\rm hs}$, satisfy the following assumptions:
\begin{itemize}
\item $q_S^{\rm hs}$ is symmetric and positive semi-definite;
\item boundary conditions:
\[q_S^{\rm hs}(\xx,\yy)=0 \text{ whenever }x_3=0\text{ or }y_3=0;\]
\item horizontal stationarity:
\[q_S^{\rm hs}(\xx+(\vv',0),\yy+(\vv',0))=q_S^{\rm hs}(\xx,\yy) \qquad \forall\xx,\yy\in\D^{\rm hs}, \vv'\in\R^2;\]
\item regularity: $q_S^{\rm hs}$ and its horizontal derivatives up to order two in each
  variable are bounded, and
\begin{equation}\label{eq:hs-regularity}
|\Delta'_{\xx}\Delta'_{\yy}q_S^{\rm hs}(\xx,\yy)|\le m(x_3)\,m(y_3)\,h(\xx'-\yy'),
\end{equation}
with $h\in L^1(\R^2)$ nonnegative and $m\colon(0,\infty)\to(0,\infty)$
such that
\[
m(r)\le r^\beta(1+r)^{-\alpha},\qquad \beta>0,\quad \alpha>\beta+1 .
\]
\end{itemize}
Then
\begin{equation}\label{eq:q33-hs}
\widetilde q^{\rm hs}_{3,3}(\xx):=\mathrm{Ra}^2\int_{\D^{\rm hs}}\int_{\D^{\rm hs}}
K_{3,3}(\xx,\yy)\,q_S^{\rm hs}(\yy,\zz)\,K_{3,3}(\xx,\zz)\,{\rm d}\zz\,{\rm d}\yy,\qquad \xx\in \D^{\rm hs},
\end{equation}
depends only on $x_3$ by horizontal stationarity, and
\[
\widetilde q_{3,3}(x_3)\lesssim\Ra^2x_3^2
\quad \text{ for } 0<x_3\lesssim 1.
\]
\end{proposition}
\begin{remark}\label{rem:q13-q23}
One may ask why Proposition~\ref{prop:halfspace} only concerns $\widetilde q_{3,3}$ among the entries of $\widetilde Q_{\ub}$. The Nusselt number measures the vertical heat flux, i.e. the third component of
$\left(\mathrm{Id}+\frac12\widetilde Q_{\ub}\right)\nabla E$. Hence only the last row
$\widetilde q_{3,j}$, $j=1,2,3$, of $\widetilde Q_{\ub}$ enters its bound. The
coefficients $\widetilde q_{3,1}$ and $\widetilde q_{3,2}$ do appear, but, being
horizontally stationary, they multiply horizontal derivatives of $E$, whose
horizontal averages vanish in the periodic setting (see the proof of
Lemma \ref{lem:Nu-apriori} in Section \ref{section:proof}). Therefore only
$\widetilde q_{3,3}$ plays a role. The regularity of the remaining entries is part
of the well-posedness assumption \eqref{eq:regTildeQ}.
\end{remark}

Proposition~\ref{prop:halfspace} is the core of the argument: it shows how
the boundary behaviour of $\widetilde q_{3,3}$ arises from explicit kernel
estimates in the positive half-space. In Section \ref{section:proof} we explain
how this estimate carries over to the horizontally periodic box $\D$, which
is the setting of Theorem \ref{theorem:main}. This requires adapting the
condition on $h$ (i.e. \eqref{eq:hs-regularity}) to the periodic setting (see \eqref{eq:cov-assumption}), together with three
further ingredients which we will briefly sketch: an extension of the covariance to the periodic
half-space, an unfolding argument for the periodic kernels, and an estimate
for a corrector accounting for the upper plate. We first give the proof of
Proposition \ref{prop:halfspace}.

\section{ Proof of Proposition \ref{prop:halfspace}}

As detailed before, in this section we consider the setting defined on the positive half-space $\D^{\rm hs}$.
\subsection*{Kernels}
We explicitly determine kernels $K_{i,3}$ such that the components of the vector-valued solution $\ub$ to \eqref{eq:HalfSpaceAdvDiff-T}--\eqref{eq:HalfSpaceTBddCond} on $\D^{\rm hs}$ can (formally) be written in the form 
\begin{equation}\label{ui-rep}
    u_i(\xx)=\Ra\int_{\D^{\rm hs}} K_{i,3}(\xx,\yy)S(\yy)\, {\rm d}\yy.
\end{equation}

We first observe that $u_3 = \ub \cdot \bm{e}_{x_3}$ solves the following boundary value problem
\begin{equation}\label{eq:elliptic}
\begin{cases}
\Delta u_3 = \Ra \,\Delta' S & \text{in } \D^{\rm hs} \\
u_3  = 0 & \text{at } x_3=0
\end{cases}
\end{equation}
 where we recall that $\Delta' := \partial_1^2 + \partial_2^2$. 

Next let \(G(\xib,\etab)\) solve
\begin{equation}\label{G-problem}
\begin{cases}
\Delta_{\etab} G(\xib,\cdot) = \delta_\xib & \text{in } \D^{\rm hs} \\
G(\xib,\cdot)=0 & \text{on } \partial\D^{\rm hs}\\
%\partial_{\xi_3} G(\xib,\cdot) = 0 & \text{on } \partial\D\,,
\end{cases}
\end{equation}
with $G(\xib,\etab)$ decaying for $\etab_3\rightarrow \infty$.\\
\noindent
The exact expression for $G$ can be easily deduced. Indeed, thanks to the translation invariance in the horizontal directions, 
we can take the Fourier transform (denoted by $\hat{(\cdot)}$) of $G(\xib,\etab)$ in the variable $\etab' \in \R^2$. 
Then $\widehat{G}(\xib; (\kk',\eta_3))=\int_{\R^2}e^{-i\kk'\cdot\etab'}G(\xib; (\etab',\eta_3))\, {\rm d}\etab'$ solves
$$
(\partial_{\eta_3}^2 - |\kk'|^2)\,\widehat{G}(\xib;(\kk',\eta_3))
=
\delta(\eta_3 - \xi_3)\,e^{-i\kk'\cdot \xib'},
$$
with boundary condition $\widehat{G}(\xib;\kk',0)=0$ and decay as $\eta_3\to\infty$.

We write $\widehat G=e^{-i\boldsymbol k'\cdot\boldsymbol\xi'}H$,
where $(\partial^2_{\eta_3}-|\boldsymbol k'|^2)H=\delta(\eta_3-\xi_3)$, with
$H=0$ at $\eta_3=0$ and decay at infinity. For $\eta_3\neq\xi_3$ the equation
is homogeneous. Using $H=0$ at $\eta_3=0$, and excluding the growing
exponential for $\eta_3>\xi_3$ by the decay at infinity, we obtain
\[
H(\eta_3)=\begin{cases}
C_1\big(e^{|\boldsymbol k'|\eta_3}-e^{-|\boldsymbol k'|\eta_3}\big), & 0<\eta_3<\xi_3,\\[2pt]
C_2\,e^{-|\boldsymbol k'|\eta_3}, & \eta_3>\xi_3 .
\end{cases}
\]
The constants $C_1$ and $C_2$ are fixed by two conditions at $\eta_3=\xi_3$, both
encoding the Dirac delta: $H$ is continuous (otherwise $\partial^2_{\eta_3}H$
would contain the derivative of a Dirac delta), and $\partial_{\eta_3}H$ has
a unit jump (integrate the equation over $(\xi_3-\varepsilon,\xi_3+\varepsilon)$
and let $\varepsilon\to0$). This yields
$C_1=-\frac{e^{-|\boldsymbol k'|\xi_3}}{2|\boldsymbol k'|}$ and
$C_2=-\frac{e^{|\boldsymbol k'|\xi_3}-e^{-|\boldsymbol k'|\xi_3}}{2|\boldsymbol k'|}$, and therefore we obtain
\begin{equation}\label{G-FT}
\widehat{G}(\xib;\kk',\eta_3)
=
-\frac{e^{-i\kk'\cdot \xib'}}{2|\kk'|}
\left(
e^{-|\kk'||\eta_3-\xi_3|}
-
e^{-|\kk'|(\eta_3+\xi_3)}
\right).
\end{equation}
Set $a=|\eta_3-\xi_3|$ and $b=(\eta_3+\xi_3)$. We use that 
$$\mathcal{F}^{-1}_{\kk'\rightarrow \etab'}(e^{-i\kk'\cdot \xib'}f(\kk'))=(\mathcal{F}^{-1}f)(\etab'-\xib')\,$$
and apply
$$\mathcal{F}^{-1}_{\kk'\rightarrow \etab'}\left(\frac{e^{-|\kk'|\gamma}}{|\kk'|}\right)(\boldsymbol{\zeta})=\frac{C}{\sqrt{|\boldsymbol{\zeta}|^2+\gamma^2}}$$
with $\gamma=a$ or $\gamma=b$ and $\boldsymbol{\zeta}=\etab'-\xib'$, to deduce the representation of $G$ in physical space:
\begin{equation}\label{green-kernel}
	G(\xib,\etab) =-\frac{1}{4\pi}\left( \frac{1}{|\xib - \etab|}-\frac{1}{|\xib^* - \etab|}\right)\,,
\end{equation}
where $\xib^{\ast}$ denotes the reflection across boundary, i.e. $\xib^{*} = (\xi_1,\xi_2,-\xi_3)$. 
Formula \eqref{green-kernel}, with $C=-\frac1{4\pi}$, is the classical
Dirichlet Green function of the half-space obtained by the method of images;
see \cite[Section 2.2.4]{Evans2022}, where the opposite sign convention
$-\Delta\Phi=\delta$ is used. We have included its derivation via the
Fourier transform in the horizontal variables, since the mixed
representation \eqref{G-FT} is the one used in the estimates below. In particular, it is easy to see that, for fixed $\xi_3,\eta_3>0$ and as
$|\boldsymbol\xi'-\boldsymbol\eta'|\to\infty$,
\begin{equation}\label{G-decay-hor}
    G(\xib,\etab)=O(|\xib'-\etab'|^{-3})\,,
\end{equation}
and 
\begin{equation}\label{nablaG-decay-hor}
\nabla'_{\etab}G(\xib,\etab)=O(|\xib-\etab'|^{-4})\,.
\end{equation}
We now define
\begin{equation}\label{K33}
\begin{aligned}
    K_{3,3}(\xib,\etab)&:=\Delta'_{\etab}G(\xib,\etab)\\
&=-\frac{1}{4\pi}\frac{1}{|\etab-\xib|^3}
+\frac{1}{4\pi}\frac{1}{|\etab-\xib^*|^3}
+\frac{3}{4\pi}\frac{(\eta_3-\xi_3)^2}{|\etab-\xib|^5}
-\frac{3}{4\pi}\frac{(\eta_3+\xi_3)^2}{|\etab-\xib^*|^5}.
\end{aligned}
\end{equation}
With this we infer in \eqref{eq:elliptic} that
\begin{align}
	u_3(\xx) &= \Ra \int_{\D^{\rm hs}} G(\xx, \yy) (\Delta'_{\yy} S)( \yy) {\rm d} \yy \notag\\
	%&= \Ra \int_\D (\Delta^\yy_h G)(\xx,\yy) S(t,\yy) {\rm d} \yy\\
    &= \Ra \int_{\D^{\rm hs}} K_{3,3}(\xx,\yy) S(\yy) {\rm d} \yy\,\label{u3-rep}
\end{align}
in the sense of stochastic distributions.
From \eqref{K33} it can easily be deduced that $K_{3,3}$ satisfies the following crucial properties:
\begin{align}
K_{3,3}(\xx,\yy) &= K_{3,3}(\xx,\yy) \label{K-symmetry}\\
K_{3,3}(r\xx,r\yy) &= r^{-3}K_{3,3}(\xx,\yy), \qquad r>0 \label{K-scaling}\\
K_{3,3}(\xx+(\vv',0), \yy+(\vv',0)) &= K_{3,3}(\xx,\yy)
\quad \text{for all } \vv'\in \mathbb{R}^2. \label{Ktranslation}
\end{align}

\bigskip

The kernels $K_{i,3}$ with $i=1,2$ can be easily derived as follows: since
the forcing in Darcy's law acts only in the vertical direction, the
horizontal velocity is a horizontal gradient, $\boldsymbol u'=-\nabla'_{\xx}p$,
thus after Fourier transform in the horizontal directions
($\xx'\to\boldsymbol k'$), $\hat{\ub}'=\alpha\boldsymbol k'$
is parallel to $\boldsymbol k'$. The incompressibility condition
$i\boldsymbol k'\cdot\hat{\ub}'+\partial_3\hat u_3=0$ then
determines $\alpha$, and we find
\begin{equation}
\hat{u}_i(\boldsymbol{k}', x_3)=\frac{ik_i}{|\boldsymbol{k}'|^2}\partial_3\hat{u}_3(\boldsymbol{k}', x_3).
\end{equation}
In physical space we obtain 
\begin{equation}
u_i(\xx', x_3)=-\partial_i(\Delta'_{\xx})^{-1}\partial_3u_3(\xx', x_3)\,.
\end{equation}
From this, using \eqref{u3-rep} we conclude that $u_i$ with $i=1,2$ can be written as \eqref{ui-rep}, with kernels given by
\begin{equation}
K_{i,3}(\xx,\yy)=-\partial_{i}\partial_{3}(\Delta'_{\xx})^{-1}K_{3,3}(\xx,\yy)=-\partial_{i}\partial_{3}G(\xx,\yy).
\end{equation}
\subsection*{Analysis of the coefficients $\widetilde{q}_{3,j}$}
In view of the previous step, here we will analyse the coefficients
\begin{equation}
    \widetilde{q}_{i,j}(\xx)=\Ra^2 \int_{\D^{\rm hs}}\int_{\D^{\rm hs}} K_{i,3}(\xx,\xib)q_S^{\rm hs}(\xib,\etab)K_{j,3}(\etab,\xx)\, {\rm d}\xib\, {\rm d}\etab
\end{equation}
with the kernels derived in the last step and show some important properties which stem from the assumptions on $q_S^{\rm hs}$. Observe that, clearly, $\widetilde{Q}_\ub = [\widetilde{q}_{i,j}]_{i,j=1,\dots,3}$ is positive semi-definite.\\
\noindent
\textit{Symmetry}: From the symmetry of $q_S^{\rm hs}$ we deduce the symmetry of the coefficients $\widetilde{q}_{i,j}$, hence
\begin{equation}
\widetilde{q}_{i,3}(\xx)= \widetilde{q}_{3,i}(\xx).
\end{equation}
\noindent
\textit{Horizontal stationarity}: From the horizontal stationarity of the coefficients $q_S$ in \eqref{hor-stat} we deduce that for all $\vv'\in \R^2$
\begin{equation}
\widetilde{q}_{i,3}(\xx+(\vv',0))=\widetilde{q}_{i,3}(\xx)\,.
\end{equation}
In particular, $\widetilde{q}_{i,3}$ are independent of $\xx'$. In what follows we can fix $\xx=({\boldsymbol{0}'}, x_3)$ and write $\widetilde{q}_{i,3}({\boldsymbol{0}'}, x_3)=\widetilde{q}_{i,3}(x_3)$ for all $i=1,2,3$.\\
\noindent
\textit{Scaling:}
Near the boundary, the coefficient $\widetilde{q}_{3,3}$ satisfies 
\begin{equation}\label{q33-decay}
\widetilde{q}_{3,3}(x_3)\lesssim \Ra^2 x_3^2 \quad \mbox{ for } 0<x_3\lesssim 1.
\end{equation}
\underline{Argument for \eqref{q_33-bound}}:
\noindent
Let $\xx=(\mathbf{0}',x_3)\in \D^{\rm hs}$, and recall that
$$
\widetilde{q}_{3,3}(\xx)
= \Ra^2
\int_{\D^{\rm hs}}\int_{\D^{\rm hs}}
K_{3,3}(\xx,\yy)\,q_S^{\rm hs}(\yy,\zz)\,K_{3,3}(\xx,\zz)\,{\rm d}\zz\,{\rm d}\yy,
$$
as well as
$$
K_{3,3}(\xx,\yy)=\Delta'_{\yy}G(\xx,\yy).
$$
Hence
$$
\widetilde{q}_{3,3}(\xx)
= \Ra^2
\int_{\D^{\rm hs}}\int_{\D^{\rm hs}}
\Delta'_{\yy}G(\xx,\yy)\,q_S^{\rm hs}(\yy,\zz)\,\Delta'_{\zz}G(\xx,\zz)\,{\rm d}\zz\,{\rm d}\yy.
$$
Integrating by parts in the horizontal variables, we obtain
$$
\widetilde{q}_{3,3}(\xx)
= \Ra^2
\int_{\D^{\rm hs}}\int_{\D^{\rm hs}}
G(\xx,\yy)\,\Delta'_{\yy}\Delta'_{\zz}q_S^{\rm hs}(\yy,\zz)\,G(\xx,\zz)\,{\rm d}\zz\,{\rm d}\yy\,,
$$
where we used the boundary conditions in \eqref{G-problem} and the decay
conditions in \eqref{G-decay-hor} and \eqref{nablaG-decay-hor}.\footnote{Moving
$\Delta'_{\yy}$ and $\Delta'_{\zz}$ from $G$ onto $q_S$ requires two integrations by parts in each horizontal variable. On a disc of radius $R$,
the boundary terms are of the form
$\oint_{|\yy'|=R}\big(G\,\partial_\nu q_S-q_S\,\partial_\nu G\big)$, and similarly in $\zz'$. Since $q_S$ and its horizontal derivatives up to order two in each variable are bounded, \eqref{G-decay-hor} and \eqref{nablaG-decay-hor} show that these terms are of order $R^{-2}$ and $R^{-3}$ respectively, hence vanish as $R\to\infty$.}
Therefore,
$$
|\widetilde{q}_{3,3}(\xx)|
\leq \Ra^2
\int_{\D^{\rm hs}}\int_{\D^{\rm hs}}
|G(\xx,\yy)|\,|\Delta'_{\yy}\Delta'_{\zz}q_S^{\rm hs}(\yy,\zz)|\,|G(\xx,\zz)|\,{\rm d}\zz\,{\rm d}\yy.
$$
Using the assumption 
$$
|\Delta'_{\yy}\Delta'_{\zz}q_S^{\rm hs}(\yy,\zz)|
\leq
C\,m(y_3)m(z_3)h(\yy'-\zz'),
$$
we infer that
\begin{align*}
    &|\widetilde{q}_{3,3}(\xx)|\\
&\leq
C \Ra^2
\int_{\R_+}\int_{\R_+}
m(y_3)m(z_3)
\\
&\qquad\qquad\qquad\qquad\left(
\int_{\R^2}\int_{\R^2}
|G(\xx,\yy)|\,h(\yy'-\zz')\,|G(\xx,\zz)|\,{\rm d}\zz'\,{\rm d}\yy'
\right)
{\rm d}z_3\,{\rm d}y_3.
\end{align*}
Now, for fixed $\xx\in \D^{\rm hs}$ and $y_3,z_3>0$, define
$$
f_{\xx,y_3}(\yy'):=|G(\xx,(\yy',y_3))|.
$$
Then
\begin{align*}
    &|\widetilde{q}_{3,3}(\xx)|\\
&\leq
C \Ra^2
\int_{\R_+}\int_{\R_+}
m(y_3)m(z_3)\\
&\qquad\qquad\qquad\qquad\int_{\R^2}
f_{\xx,y_3}(\yy')
\left(
\int_{\R^2} f_{\xx,z_3}(\zz')\,h(\yy'-\zz')\,{\rm d}\zz'
\right)
{\rm d}\yy'\,{\rm d}z_3\,{\rm d}y_3.
\end{align*}
Since
$$
\int_{\R^2} f_{\xx,z_3}(\zz')\,h(\yy'-\zz')\,{\rm d}\zz'
=
(f_{\xx,z_3}\ast h)(\yy'),
$$
we can rewrite the previous bound as
$$
|\widetilde{q}_{3,3}(\xx)|
\leq
C \Ra^2
\int_{\R_+}\int_{\R_+}
m(y_3)m(z_3)
\int_{\R^2}
f_{\xx,y_3}(\yy')\,(f_{\xx,z_3}\ast h)(\yy')\,{\rm d}\yy'\,{\rm d}z_3\,{\rm d}y_3.
$$
By Cauchy--Schwarz and Young's convolution inequality,
\begin{align*}
\int_{\R^2}
f_{\xx,y_3}(\yy')\,(f_{\xx,z_3}\ast h)(\yy')\,{\rm d}\yy'
&\leq
\|f_{\xx,y_3}\|_{L^2(\R^2)}
\|f_{\xx,z_3}\ast h\|_{L^2(\R^2)}\\
&\leq
\|f_{\xx,y_3}\|_{L^2(\R^2)}
\|f_{\xx,z_3}\|_{L^2(\R^2)}
\|h\|_{L^1(\R^2)}.
\end{align*}
Hence, using $h\in L^1(\R^2)$,
$$
|\widetilde{q}_{3,3}(\xx)|
\leq
C \Ra^2
\int_{\R_+}\int_{\R_+}
m(y_3)m(z_3)
\|f_{\xx,y_3}\|_{L^2(\R^2)}
\|f_{\xx,z_3}\|_{L^2(\R^2)}
\,{\rm d}z_3\,{\rm d}y_3,
$$
hence this becomes

\begin{equation}\label{q_33-bound}
|\widetilde{q}_{3,3}(\xx)|\leq C \Ra^2 I(x_3)^2
\end{equation}
where 
$$I(x_3):=
\int_0^\infty
m(y_3)\,
\|G(\xx,(\cdot,y_3))\|_{L^2(\R^2)}
\,{\rm d}y_3.$$

Observe that, taking the $L^2-$norm of \eqref{G-FT} and applying Plancherel's theorem, we have
\begin{align*}
    \|G(\xx,(\cdot,y_3))\|_{L^2(\R^2)}^2 &=
\int_{\R^2}|\widehat{G}(\xx;(\kk,y_3))|^2\,{\rm d}\kk\\
&\lesssim
\int_{\R^2}\frac{1}{|\kk|^2}
\left(e^{-|\kk||y_3-x_3|}-e^{-|\kk|(y_3+x_3)}\right)^2{\rm d}\kk.
\end{align*}
Passing to polar coordinates and setting
$$a:=|y_3-x_3|,\qquad b:=y_3+x_3,$$
we obtain
$$\int_{\R^2}\frac{1}{|\kk|^2}\left(e^{-|\kk|a}-e^{-|\kk|b}\right)^2
{\rm d}\kk\lesssim
\int_0^\infty\frac{1}{r}\left(e^{-2ar} - 2e^{-r(a+b)} + e^{-2br}\right)\,{\rm d}r.$$
Using the identity
$$\int_0^\infty \frac{e^{-\alpha r}-e^{-\beta r}}{r}\,{\rm d}r
=
\log\frac{\beta}{\alpha},
\qquad \alpha,\beta>0,$$
we conclude that
$$\|G(\xx,(\cdot,y_3))\|_{L^2(\R^2)}^2\lesssim
\log\,\left(\frac{(a+b)^2}{4ab}\right)\,
%=\log\,\left(\frac{(y_3+x_3)^2}{4|y_3-x_3|(y_3+x_3)}\right)
\,,$$
where we split the integrand as
$\big(e^{-2ar}-e^{-r(a+b)}\big)+\big(e^{-2br}-e^{-r(a+b)}\big)$ and applied
the above identity to each bracket, obtaining
$\log\frac{a+b}{2a}+\log\frac{a+b}{2b}=\log\frac{(a+b)^2}{4ab}$.

\medskip

We now split
\begin{equation}\label{I3}
I(x_3)=\int_0^\infty m(y_3)\|G(\xx,(\cdot,y_3))\|_{L^2} \, {\rm d}y_3=
I_-(x_3)+I_0(x_3)+I_+(x_3),
\end{equation}
where
\begin{eqnarray*}
   I_-(x_3)&=&\int_0^{\frac{x_3}{2}} m(y_3)\|G(\xx,(\cdot,y_3))\|_{L^2} \, {\rm d}y_3, \\
   I_0(x_3)&=& \int_{\frac{x_3}{2}}^{2x_3} m(y_3)\|G(\xx,(\cdot,y_3))\|_{L^2} \, {\rm d}y_3,\\
    I_+(x_3)&=& \int_{2x_3}^\infty m(y_3)\|G(\xx,(\cdot,y_3))\|_{L^2} \, {\rm d}y_3\,,
\end{eqnarray*}
and compute each integral separately.

\medskip

\emph{Estimate for}  $I_-$: In this region $y_3\leq \frac{x_3}{2}$, so
$a=x_3-y_3$ and $b=y_3+x_3$. In turn  $a+b=2x_3$ and $ab=-y_3^2+x_3^2$. Then 
\begin{equation*}
    \log\,\left(\frac{(a+b)^2}{4ab}\right)=
    -\log\,\left(1-\left(\frac{y_3^2}{x_3^2}\right)\right)\,.
\end{equation*}
Setting $X=\frac{y_3^2}{x_3^2}<\frac{1}{4}$, one can find a constant $C>0$ such that $-\log(1-X)\leq CX$, implying
$$\|G(\xx,(\cdot,y_3))\|_{L^2}\lesssim \frac{y_3}{x_3}\,.$$
Here we can use the assumption that, near the boundary, $m(y_3)\lesssim y_3^{\beta}$, and obtain
\begin{equation*}
    I_{-}(x_3)\lesssim \int_0^{\frac{x_3}{2}}y_3^{\beta}\frac{y_3}{x_3}\, {\rm d}y_3\sim \frac{1}{x_3}x_3^{\beta+2}=x_3^{\beta+1}\,.
\end{equation*}

\medskip

\emph{Estimate for} $I_+$: In this region $y_3\geq 2x_3$, so
$a=y_3-x_3$ and $b=y_3+x_3$. In turn  $a+b=2y_3$ and $ab=y_3^2-x_3^2$. Then 
\begin{equation*}
    \log\,\left(\frac{(a+b)^2}{4ab}\right)=
    -\log\,\left(1-\left(\frac{x_3^2}{y_3^2}\right)\right)\,.
\end{equation*}
Setting $X=\frac{x_3^2}{y_3^2}\leq\frac{1}{4}$, one can find a constant $C>0$ such that $-\log(1-X)\leq CX$, implying
$$\|G(\xx,(\cdot,y_3))\|_{L^2}\lesssim \frac{x_3}{y_3}\,.$$

Here, if $2x_3\leq 1$, we split the integral further\footnote{Note that there is no need to split the integral further when $2x_3\geq 1$.}: 
$$I_{+}(x_3)=\int_{2x_3}^1+\int_{1}^{\infty}m(y_3)\|G(\xx,(\cdot,y_3))\|_{L^2} \, {\rm d}y_3\,.$$
For $2x_3\leq y_3\leq 1$ we use the assumption $m(y_3)\lesssim y_3^{\beta}$, obtaining
$$\int_{2x_3}^{1}y_3^{\beta}\frac{x_3}{y_3}\lesssim x_3\,.$$
If instead $y_3\geq 1$, we use 
$m(y_3)\lesssim y_3^{\beta-\alpha}$ and deduce
$$\int_{1}^{\infty}y_3^{\beta-\alpha}\frac{x_3}{y_3}\lesssim x_3\, \quad \mbox{ for } \beta <\alpha\,.$$

\medskip

\emph{Estimate for} $I_0$: we rewrite
$$\log\,\left(\frac{(a+b)^2}{ab}\right)
=
\log\,\left(\frac{a+b}{a}\right)
+
\log\,\left(\frac{a+b}{b}\right).$$
In the region $\frac{x_3}{2} \leq y_3 \leq 2x_3$, we have $b \sim x_3$ and $a+b \sim x_3$, so that
$$\frac{a+b}{b} \sim 1,
\qquad
\frac{a+b}{a} \lesssim 1 + \frac{x_3}{|x_3-y_3|}.$$
Hence,
\[
\|G(\xx,(\cdot,y_3))\|^2_{L^2(\R^2)}\lesssim 1+\log\Big(1+\frac{x_3}{|x_3-y_3|}\Big).
\]
Here we use the assumption $m(y_3)\lesssim y_3^\beta\sim x_3^\beta$, deducing\footnote{\[
I_0(x_3)\lesssim x_3^\beta\int_{|r|\lesssim x_3}\Big(1+\log\Big(1+\frac{x_3}{|r|}\Big)\Big)^{1/2}{\rm d}r
= x_3^{\beta+1}\int_{|s|\lesssim 1}\Big(1+\log\Big(1+\frac{1}{|s|}\Big)\Big)^{1/2}{\rm d}s
\sim x_3^{\beta+1},
\]
where we substituted $r=x_3s$ and used that the last integral is finite,
since the logarithm is integrable at $s=0$.}\[
I_0(x_3)\lesssim x_3^\beta\int_{|r|\lesssim x_3}\Big(1+\log\Big(1+\frac{x_3}{|r|}\Big)\Big)^{1/2}{\rm d}r\sim x_3^{\beta+1}.
\]
Collecting all estimates we obtain
$$I(x_3) \lesssim x_3+x_3^{\beta+1}\lesssim x_3 \quad \mbox{ for } x_3\rightarrow 0\,$$
which concludes the proof of \eqref{q33-decay}.\\

Interestingly, the dominant contribution to the boundary behaviour does not arise from the singularity of the kernel near the diagonal, but rather from the nonlocal interaction with regions away from the diagonal. The diagonal contribution is integrable and subleading, while the far-field interaction determines the scaling.\\
\noindent

\section{Proof of Theorem \ref{theorem:main}}\label{section:proof}

The proof of Theorem \ref{theorem:main} follows three steps. First, we recall a bounding procedure for the Nusselt number, developed in
\cite{FLN26a} for a general stochastic velocity field $\ub$ of the form
\eqref{eq:uNoise}, and adapt it to our setting. As it turns out, the
corresponding upper bound merely depends on the entry $\widetilde q_{3,3}$ of
$\widetilde Q_\ub$ near the lower plate (Lemma~\ref{lem:Nu-apriori}). Second,
we bound $\widetilde q_{3,3}$ in the box $\D$. As in \cite{FLN26b}, the main
contribution comes from the corresponding kernels in the half-space
$\D^{\rm hs}$, which are analysed in
Proposition~\ref{prop:halfspace}; these are then appropriately periodised and
corrected to transfer back to the box $\D$. Third, we combine the two steps
and optimise over the boundary-layer thickness $\delta$.

\subsection*{Step 1: A general upper bound on the Nusselt number}

\begin{lemma}[A priori bound on the Nusselt number]
\label{lem:Nu-apriori}
Let $T$ be a solution of \eqref{eq:ItoForm} as in
Definition~\ref{def:solution} for every $\tau>0$, with initial datum
$0\le T_0\le1$, and let $E:=\mathbb E[T]$ be the corresponding solution of
\eqref{eq:E-strip}. Assume that $\widetilde Q_{\boldsymbol u}$ satisfies
\eqref{eq:regTildeQ}, is positive semidefinite, vanishes at $x_3=0$,
and has entries depending on $x_3$ only. Then, for every $\delta\in(0,1]$,
\begin{equation}\label{Nu-apriori}
  \mathrm{Nu}\le\frac2\delta+\frac{1}{4\delta^2}\int_0^\delta
  |\widetilde q_{3,3}(x_3)|^2\,\mathrm dx_3 .
\end{equation}
\end{lemma}

\begin{proof}
For $t>0$ we denote by
\begin{equation*}
  \langle f\rangle_t(x_3) := \frac{1}{t}\int_0^t \frac{1}{L^2}\int_{[0,L)^2} f(s,\boldsymbol{x}',x_3)\,\mathrm{d}\boldsymbol{x}'\,\mathrm{d}s
\end{equation*}
the finite-time horizontal average, such that
\[\langle f\rangle = \limsup_{t\to\infty} \langle f\rangle_t.\]
Applying the average to \eqref{eq:E-strip}, we have 
	\begin{equation*}
		 \partial_{3} \left\langle \left[\left({\rm Id}+\frac 12 \widetilde{Q}_{\ub}\right)\nabla E\right]^{(3)}\right\rangle_t=\frac{1}{tL^2}\int_{[0,L)^2}E(t,\xx',x_3)-E(0,\xx',x_3)\, {\rm d}\xx'\,.
	\end{equation*}    
    Denote
    \[R_t(x_3):=\frac{1}{tL^2}\int_{[0,L)^2}E(t,\xx',x_3)-E(0,\xx',x_3)\, {\rm d}\xx'\]
    and notice that
    \[|R_t|\leq \frac{1}{t}\]
    by the maximum principle.
	Integrating the last identity in $x_3$ we have 
    	\begin{equation}\label{R1}
		 \left\langle \left[\left({\rm Id}+\frac 12 \widetilde{Q}_{\ub}\right)\nabla E\right]^{(3)}\right\rangle_t(x_3)=\left.\left\langle \left[\left({\rm Id}+\frac 12 \widetilde{Q}_{\ub}\right)\nabla E\right]^{(3)}\right\rangle_t\right|_{x_3=0}+\int_0^{x_3}R_t(z)\,{\rm d}z\,.
	\end{equation}  
    Due to the boundary conditions on $\widetilde{Q}_\ub$ we have
	\begin{equation}\label{R2}
    \left.\left\langle \left[\left({\rm Id}+\frac 12 \widetilde{Q}_{\ub}\right)\nabla E\right]^{(3)}\right\rangle_t\right|_{x_3=0}=: - \Nu_t\,,
    \end{equation}
    and, by \eqref{def:Nu}, it holds
    \[\Nu=\limsup_{t\rightarrow \infty}\Nu_t\,.\]
	Therefore for any $\delta \in(0,1]$ we obtain
	\begin{equation}\label{eq:NuDeltaInt}
		- \Nu_t = \frac{1}{\delta} \int_0^{\delta} \left\langle \left[\left({\rm Id}+\frac 12 \widetilde{Q}_{\ub}\right)\nabla E\right]^{(3)}\right\rangle_t {\rm d}x_3+ \hat{R}_t\,,
	\end{equation}
    where $\hat{R}_t$ satisfies $|\hat{R}_t|\le\frac1t$.
	Notice that
    \[ \left\langle \left[\left({\rm Id}+\frac 12 \widetilde{Q}_{\ub}\right)\nabla E\right]^{(3)}\right\rangle_t=\frac 12 \langle  \widetilde{q}_{3,1}\partial_1 E\rangle_t+\frac 12\langle   \widetilde{q}_{3,2}\partial_2 E\rangle_t+\left\langle  \left(1+\frac 12 \widetilde{q}_{3,3}\right)\partial_3 E\right\rangle_t\,,\]
    and using the horizontal stationarity of the coefficients $\widetilde{q}_{3,j}$, which thus only depend on $x_3$,\footnote{see Proposition \ref{prop:halfspace} and its periodic counterpart} we obtain
    \begin{align*} 
    &\left\langle \left[\left({\rm Id}+\frac 12 \widetilde{Q}_{\ub}\right)\nabla E\right]^{(3)}\right\rangle_t\\
    &=\frac 12\widetilde{q}_{3,1}(x_3)  \langle  \partial_1 E\rangle_t+\frac 12\widetilde{q}_{3,2}(x_3)\langle   \partial_2 E\rangle_t+\left(1+\frac 12 \widetilde{q}_{3,3}(x_3)\right)\langle  \partial_3 E\rangle_t\\
    &=\left(1+\frac 12 \widetilde{q}_{3,3}(x_3)\right)\langle  \partial_3 E\rangle_t\,,
    \end{align*}
    where we used that $\langle \partial_i E\rangle_t=0$ for $i=1,2$ due to periodicity.
    Hence, the localized Nusselt number identity reduces to 
    	\begin{equation*}
		- \Nu_t = \frac{1}{\delta} \int_0^{\delta} \left(1+\frac 12 \widetilde{q}_{3,3}(x_3)\right)\langle  \partial_3 E\rangle_t {\rm d}x_3+\hat{R}_t.
	\end{equation*}
    Now observe that, on the one hand it holds
    \[\int_0^{\delta}\langle \partial_3 E\rangle_t\, {\rm d}x_3=\langle E(\delta)\rangle_t-\langle E(0)\rangle_t\geq -1\,,\]
    because of the boundary conditions and the fact that $E\geq 0$ by the maximum principle.
     On the other hand, by the Cauchy--Schwarz inequality in $x_3$ and Jensen's inequality for the normalized space-time average, $|\langle\partial_3E\rangle_t|^2\le \langle|\partial_3E|^2\rangle_t$, we obtain
    \[\left|\int_0^{\delta}\frac 12\widetilde{q}_{3,3}(x_3)\langle\partial_3E\rangle_t\, {\rm d}x_3\right|\leq \left(\int_0^{\delta}\left|\frac 12\widetilde{q}_{3,3}(x_3)\right|^2\, {\rm d}x_3\right)^{\frac 12}\left(\int_0^{\delta}\langle|\partial_3E|^2\rangle_t \,{\rm d}x_3\right)^{\frac 12}\,.\]
    Since it holds
    \[\int_0^{\delta}\langle | \partial_3 E|^2 \rangle_t {\rm d}x_3\leq \int_0^1 \left \langle \left| \left( {\rm Id} + \frac{1}{2}\widetilde{Q}_\ub\right)^{\frac{1}{2}}\nabla E\right|^2\right \rangle_t{\rm d}x_3\leq \Nu_t+\frac{1}{t},\]
	where the last inequality follows from the energy inequality at fixed $t$ (compare with the proof of \cite[Lemma 3.2]{FLN26a}), we conclude
	\[-\Nu_t\geq -\frac{1}{\delta}-\frac 12\Nu_t-\frac 18 \frac{1}{\delta^2}\int_0^{\delta}|\widetilde{q}_{3,3}(x_3)|^2\, {\rm d}x_3-\frac{3}{2t}\,,\]
    implying 
    \[\Nu_t\lesssim\frac{1}{\delta}+\frac{1}{\delta^2}\int_0^{\delta}|\widetilde{q}_{3,3}(x_3)|^2\, {\rm d}x_3+\frac{3}{t} \]
    and, taking the $\limsup$ as $t\rightarrow \infty$, we obtain \eqref{Nu-apriori}.
\end{proof}
\begin{remark}\label{rem:upper-plate}
In the proof we did not use the temperature (boundary) value at $x_3=1$, nevertheless the finite height gap is crucial for the Nusselt number to be meaningful, as we explain in this remark.
Indeed suppose the problem were posed in the periodic half-space
$\mathbb{T}^2_L\times(0,\infty)$, with $0\le E\le1$ and $0\le\widetilde q_{3,3}\le M$.
Then from \eqref{R1} and \eqref{R2} we would obtain for every $x_3>0$:
\[
\left(1+\frac12\widetilde q_{3,3}(x_3)\right)\langle\partial_3E\rangle_t(x_3)
=-\Nu_t+\int_0^{x_3}R_t(z)\,{\rm d}z.
\]
Dividing by $1+\frac12\widetilde q_{3,3}$ and integrating over $(0,H)$, we
would obtain, for every $H>0$,
\[
\frac{H}{1+\frac12M}\,\Nu_t\leq \frac{H}{1+\frac12 \widetilde{q}_{3,3}(x_3)}\,\Nu_t\leq \langle E\rangle_t(0)-\langle E\rangle_t(H)+\frac{H^2}{t}
\le1+\frac{H^2}{t},
\]
and hence, letting $t\to\infty$ and then $H\to\infty$, $\Nu=0$. In other
words, a fixed temperature drop spread over an infinite depth produces no
heat transport. In the layer $\D$, the drop occurs across a gap of finite
height, and the Nusselt number is nontrivial.
\end{remark}
\subsection*{Step 2: From the half-space to the box}

In $\D$, $u_3$ solves $\Delta u_3=\mathrm{Ra}\,\Delta' S$ with $u_3=0$ at $x_3\in\{0,1\}$. Hence
\[u_3(\xx)=\Ra\int_\D G^\D(\xx,\yy)\,(\Delta'_{\yy}S)(\yy)\,{\rm d}\yy,\]
where $G^\D$ is the Dirichlet Green's function of $\D$. Moving the horizontal derivatives onto $G^\D$ by integration by parts on $\mathbb{T}^2_L$, which produces
no boundary terms, we write
\[
u_3(\xx)=\Ra\int_\D K^\D_{3,3}(\xx,\yy)\,S(\yy)\,{\rm d}\yy,
\qquad K^\D_{3,3}(\xx,\yy):=\Delta'_{\yy}G^\D(\xx,\yy).
\]
Since $S=\sqrt{\mathcal Q_S}\,\dot W$, the vertical velocity $u_3$ is of the
form \eqref{eq:uNoise}, and the $(3,3)$-entry of the kernel of $\mathcal Q_\ub$
is
\[
q_{3,3}(\xx,\xx^{\ast})=\Ra^2\int_\D\int_\D K^\D_{3,3}(\xx,\yy)\,q_S(\yy,\zz)\,
K^\D_{3,3}(\xx^{\ast},\zz)\,{\rm d}\zz\,{\rm d}\yy ,
\]
such that, formally, $\mathbb E[u_3(t,\xx)\,u_3(s,\xx^{\ast})]=\delta(t-s)\,q_{3,3}(\xx,\xx^{\ast})$.
Integrating by parts once more in the horizontal variables, now moving the
Laplacians onto $q_S$, we obtain for the diagonal
$\widetilde q_{3,3}(\xx)=q_{3,3}(\xx,\xx)$
\[
\widetilde q_{3,3}(\xx)=\Ra^2\int_\D\int_\D G^\D(\xx,\yy)\,
\Delta'_{\yy}\Delta'_{\zz}q_S(\yy,\zz)\,G^\D(\xx,\zz)\,{\rm d}\zz\,{\rm d}\yy .
\]
Thus all coefficients are expressed in terms of the kernel $q_\Delta:=\Delta'_{\yy}\Delta'_{\zz}q_S$, which, being the covariance of
$\Delta'S$, is symmetric, positive semi-definite and horizontally stationary. We relate $G^\D$ to the explicit half-space Green's function $G$ of
\eqref{green-kernel} in three steps, following \cite{FLN26b}.\\
\noindent
\emph{Extension.} We extend $q_S$ from $\D\times\D$, where
$\D=\mathbb{T}^2_L\times(0,1)$, to the periodic half-space
$\D^{{\rm hs},L}:=\mathbb{T}^2_L\times(0,\infty)$ by zero, that is,
\[
q_S^{{\rm hs},L}(\yy,\zz):=
\begin{cases}
q_S(\yy,\zz), & y_3,z_3\in(0,1),\\
0, & \text{otherwise}.
\end{cases}
\]
Since $q_S$ vanishes at $y_3=1$ and $z_3=1$, and only horizontal
derivatives act on it, $\Delta'_{\yy}\Delta'_{\zz}q_S^{{\rm hs},L}$ is the
extension by zero of $q_\Delta$. The extended kernel is still symmetric,
positive semi-definite and horizontally stationary, and satisfies
\eqref{eq:cov-assumption} with $m$ extended by zero from $(0,1)$ to
$(0,\infty)$.\\
\noindent
\emph{Unfolding.} The Dirichlet Green's function of the periodic half-space
$\mathbb T^2_L\times(0,\infty)$ is the periodisation
$G^{{\rm hs},L}(\xx,\yy)=\sum_{\bm{k}'\in\mathbb Z^2}G(\xx,\yy+(L\bm{k}',0))$. Unfolding one of the sums, the variance $\widetilde q^{\,{\rm hs},L}_{3,3}$ of the periodic half-space problem equals the half-space expression analysed in
Proposition~\ref{prop:halfspace}, with the kernels now non-periodic while
$q_\Delta$ stays periodic. The argument of Proposition~\ref{prop:halfspace}
then applies with the condition $h\in L^1(\R^2)$ replaced by \eqref{eq:cov-assumption} with $h$ bounded and periodic (see \cite[Lemma 4.2]{FLN26b} for details).
This yields
\[
\widetilde q^{\,{\rm hs},L}_{3,3}(x_3)\lesssim\mathrm{Ra}^2x_3^2
\qquad\text{for }0<x_3\le1 ,
\]
uniformly in $L$.\\
\noindent
\emph{Corrector.} We write $G^\D=G^{{\rm hs},L}-H^L$, where the corrector
$H^L$ is harmonic in $\D$, vanishes at $x_3=0$, and accounts for the upper
plate. Arguing as in \cite{FLN26b}, we first derive a deterministic
counterpart of the estimate for the corrector, and then lift it to the
covariance level. This shows that the contribution of the corrector to
$\widetilde q_{3,3}$ is of the same order as the main term, thus
\begin{equation}\label{eq:q33-box}
\widetilde q_{3,3}(x_3)\lesssim\mathrm{Ra}^2x_3^2\qquad\text{for }0<x_3\le\tfrac12 .
\end{equation}
We point out that the whole argument is considerably simpler than in
\cite{FLN26b}. There, the Stokes equations lead to the bi-Laplacian with clamped boundary conditions. Here, Darcy's law leads to the Laplacian with a single Dirichlet condition, so the corrector is harmonic and its estimates involve only first derivatives.

\subsection*{Step 3: Conclusion}
For $\delta\le\frac12$, inserting \eqref{eq:q33-box} into
Lemma~\ref{lem:Nu-apriori} gives
\[
\Nu\lesssim\frac 1\delta+\frac 1{\delta^2}\int_0^\delta\Ra^4x_3^4\,{\rm d}x_3
\sim\frac1\delta+\Ra^4\delta^3 .
\]
The choice $\delta=\mathrm{Ra}^{-1}$, which satisfies $\delta\le\frac12$ for
$\Ra\ge2$, yields $\Nu\lesssim\Ra$.

\section*{Acknowledgements}
During this project, FF and TL have received funding from the European Research Council (ERC) under the EU-Horizon Europe ERC-2021-ADG research and innovation programme (project "Noise in Fluids", grant agreement no. 101053472), while TL has received further funding  by the Deutsche Forschungsgemeinschaft (DFG, German Research Foundation) - Projektnummer 569224218. CN gratefully acknowledges the support of TRR181 and the Scuola Normale Superiore (Pisa), which enabled mutual visits in 2021–2022, during which the project was initiated in collaboration with FF.

\end{document}